\documentclass{amsart}
\usepackage{graphicx} 
\usepackage{notation}  
\usepackage{amsrefs}

\begin{document}

\begin{abstract}
We introduce the notion of shifted super-strong fractality as a generalisation of super-strong fractality.
We show that this notion is equivalent to the probabilistic independence between actions on truncated trees and truncated subtrees.
We prove that a group acting on a bounded tree has zero fixed-point proportion if it is shifted super-strongly fractal and level-transitive; this naturally extends the analogous result for super-strong fractal groups.
In particular, this result applies to all the $\itsemidi{S}$ groups introduced by Fariña-Asategui in (\textit{Adv. Math.} 2025).
Furthermore, for any $\alpha \in [0, \log{3}/\log{3!}]$, we obtain two branch groups acting on the $3$-adic tree with Hausdorff dimension $\alpha$, zero and positive fixed-point proportion respectively.
    
\end{abstract}

\title[Independence of hdim and FPP for branch groups]
        {Independence of the Hausdorff dimension\\ 
        and the fixed-point proportion of branch groups}
\author{Danthai Sukkumnoed}
\date{December 2026}
\subjclass[2020]{Primary: 20E08, 28A78; Secondary: 60G42}
\keywords{Groups acting on rooted trees, branch groups, self-similar groups, Hausdorff dimension, fixed-point proportion}
\thanks{The author is supported by UCL Heilbronn Doctoral Partnership for his postgraduate research studentship at the Department of Statistical Sciences, UCL and was partially supported by Lund University Global Scholarship during his Bachelor's study. 
This work is supported by the Heilbronn Institute for Mathematical Research.}
\maketitle

\section{Introduction}

Let $T$ be a regular infinite rooted tree and $\Aut(T)$ be the full automorphism group on $T$ consisting of graph automorphisms fixing the root $\emp$.
A subgroup $G \subgp \Aut(T)$ may possess fractal-like properties such as self-similarity and super-strong fractality.
To be precise, let $\varphi_v: \Aut(T) \to \Aut(T_v)$ be the restriction onto the group $\Aut(T_v)$ of the subtree $T_v$ rooted at a vertex $v \in T$.
Self-similarity of $G$ is described by 
\[
    \varphi_v (G) \subsett G
\]
for any $v \in T$.
Furthermore, $G$ is super-strongly fractal if 
\[
    \varphi_v(\St_G(n)) = G
\]
for any level $n$ and $v \in T$ at level $n$, where $\St_G(n)$ is the pointwise stabiliser of level~$n$ in $G$.

These notions of fractal-like groups have many applications in group theory, complex dynamics, and ergodic theory.
Grigorchuk constructed the first examples of groups of intermediate growth in \cite{GrigorchukMilnor}, and Bartholdi and Nekrashevych solved Hubbard's twisted rabbit problem in complex dynamics using the contracting properties of iterated monodromy groups in \cite{Thurston_equiv}.
All of these groups are self-similar.
Super-strong fractality is linked to probabilistic and ergodic properties of these groups which were developed by Fariña-Asategui in \cite{Paper1}.
The ergodic theory of super-strongly fractal groups has been proven to be the key to solving long-standing open problems in arithmetic dynamics; compare \cites{FarinaRadiFPPofgeometricitGaloisgp, Paper2}.

However, there are many groups which are not super-strongly fractal, but have a similar subgroup structure. 
There are various natural examples of groups with this character.
For instance, Fariña-Asategui's counterexamples to Boston's conjecture in \cites{Boston_conjecture, GSgroups}, Siegenthaler's spinal groups with transcendental and full Hausdorff dimensions in \cite{Siegenthaler}, and Fariña-Asategui's self-similar branch $G_S$ groups in \cite{GSgroups}.
Further examples include iterated wreath products of different finite groups, such as those arising as stabilisers of the box product construction of Smith in \cite{simon_box_product}; see also~\cite{continuum_tdlc_groups}.

This motivates us to define the notion of shifted super-strong fractality. 
We say that $G$ is \textit{shifted super-strongly fractal} if:
\[
    \varphi_v(\St_G(n)) = \varphi_v(G)
\]
for every $n \geq 1$ and $v \in T$ at level $n$.

We prove in Theorem \ref{thm:shiftedidp} that shifted super-strong fractality is actually equivalent to probabilistic independence of a section at any given vertex and the action on the level at which that vertex lies, which is an important tool in the study of dynamics of groups acting on rooted trees; see for example \cites{Paper1, Paper2, FPPpolynomials, FarinaRadiRandomsubgroups}.

One of the main motivations to study probabilistic independence comes from arithmetic dynamics via the fixed-point proportion.
The \textit{fixed-point proportion} is of a group $G \subgp \Aut(T)$ is the limit
\[
    \FPP(G) := \lim_{n \rarw \infty} 
        \frac{\# \{g \in \pi_n(G): g \; \text{fixes at least one vertex at level $n$}\}}{|\pi_n (G)|}.
\]
where $\pi_n$ is the projection homomorphism onto $G/\St_G(n)$, treated as a group acting on the $n$th truncated tree $T^n$.
This quantity can also be realised as the probability of finding an element in the closure of $G$ fixing an infinite path on $T$.

Originally, the fixed-point proportion was introduced by Odoni in \cite{Odoni1985} to study the density of primes dividing an iterate of a rational map $f \in \QQ(z)$.
Similarly, the fixed-point proportion plays a prominent role in the problem of determining the proportion of periodic points of a rational map over residue fields; see \cite{periodic_points} and \cite{FPPpolynomials} for a complete solution to this problem in the polynomial case.

Fariña-Asategui and Radi proved in \cite{Paper2} that the probabilistic independence deriving from super-strong fractality forces level-transitive groups acting on regular rooted trees to have zero fixed-point proportion.
We show that the same proof strategy can be extended to shifted super-strongly fractal groups:

\begin{customthm}{A}
\label{thm:FPPzero}
    Let $T$ be a bounded tree and $G \leq \Aut(T)$ be shifted super-strongly fractal and level-transitive. Then 
    \[\FPP(G) = 0 .\] 
\end{customthm}

Another notion which was conjectured to be related to the positivity of the fixed-point proportion is the Hausdorff dimension.
When $G$ is a closed subgroup of $\Aut(T)$ acting on a regular tree with respect to the topology generated by the level-stabiliser filtration, the Hausdorff dimension of $G$ in $\Aut(T)$ is given by:
\[
    \hdim_{\Aut(T)}(G) := \liminf_{n \to \infty} \frac{\log{|G: \St_G(n)|}}{\log{|\Aut{T}: \St_{\Aut(T)}(n)|}}.
\]
Hausdorff dimension measures the size of a group inside the full automorphism group. 
It was observed in many cases that the positivity of fixed-point proportion depends oppositely on the positivity of Hausdorff dimension.
For example, the iterated Galois groups presented by Pink in \cite{Pink_positive_Hausdorff} and the authors in \cite{Many_authors_positive_Hausdorff} were shown to have positive Hausdorff dimension while having zero fixed-point proportion.
On the other hand, Jones showed in \cite{zero_fpp_jones} that the geometric iterated Galois groups of Chebyshev polynomials have positive fixed-point proportion.
The latter groups are virtually abelian and thus have zero Hausdorff dimension; see \cite{AbertVirag2005} or \cite{Jorge_on_Abert_Virag}.
Note that in all cases above, the groups are level-transitive.
This led Jones to conjecture the following:

\begin{conjecture}[see \cite{Jones_conjecture}*{Conjecture 17}]
\label{conj:jones}
Let $G \subgp \Aut(T)$ be level-transitive with $\hdim_{\Aut(T)}(G) >0$. Then $\FPP(G) = 0$.
\end{conjecture}

Nonetheless, Boston disproved Conjecture \ref{conj:jones} in \cite{boston_counterexample_to_jones} with an ad hoc construction of a group acting on a 2-adic tree.
Later, Juul in \cite{Juul_idpFPPhdim} and Radi independently in \cite{GPQgroups} constructed natural counterexamples for groups acting on d-adic trees with~$d \not\equiv 2 \mod{4}$ corresponding to the arithmetic iterated Galois groups of post-critically infinite rational functions.
Lastly, Fariña-Asategui gave counterexamples for every $d$-adic tree with $d \geq 2$ in \cite{GHgroups}.
 
All these constructions suggest that the positivity of the Hausdorff dimension is not an obstruction to the positivity of the fixed-point proportion.
Here, we show that the two quantities are completely independent of each other for any level-transitive group acting on a regular rooted tree. 
In fact, this holds even for the class of branch groups.
A branch group is a level-transitive group acting on a regular rooted tree with a tree-like subnormal subgroup structure.
The class of branch groups was introduced by Grigorchuk in 1997 and first appeared in print in \cite{Grigorchuk2000}.
We prove the following result:

\begin{customthm}{B}
\label{thm:idphdimFPP}
    Let $T$ be a $3$-adic tree. Then for any $\alpha \in [0, \log{3}/\log{3!}]$, there exist branch closed subgroups $H_1, H_2 \subgp \Aut(T)$ such that
    \begin{enumerate}
        \item $\hdim_{\Aut(T)}(H_1) = \hdim_{\Aut(T)}(H_2) = \alpha$;
        \item $\FPP(H_1) = 0$ and $\FPP(H_2) > 0$.
    \end{enumerate}
    Furthermore $H_2$ can be chosen to be a finite extension of $H_1$ in $\Aut(T)$.
\end{customthm}

Our strategy for Theorem \ref{thm:idphdimFPP}(i) is to utilise the family of $\itsemidi{S}$ groups introduced by Fariña-Asategui in \cite{GSgroups}.
We proceed by showing in Lemma \ref{lem:GSshiftedssf} that every $\itsemidi{S}$ group is shifted super strongly fractal, and thus has zero fixed-point proportion by Theorem \ref{thm:FPPzero}.
We remark that the notion of shifted super-strongly fractal is crucial as self-similar branch $\itsemidi{S}$ groups are far from satisfying any fractality conditions; see the comment proceeding \cite{GSgroups}*{Theorem A}.
Note that this construction works for any prime $p$ by \cite{GSgroups}*{Theorem A} and since $\hdim_{\Aut(T)}(W_p) = \log{p}/\log{p!}$, this is the upper bound of the Hausdorff dimension of $H_1$.

To construct $H_2$, we utilise the family of $G_H$ groups introduced by Fariña-Asategui in \cite{GHgroups}. 
The $G_H$ groups appear naturally as arithmetic iterated Galois groups and they were used in \cite{GHgroups} to solve the extension problem for branch groups.
A $G_H$ group is obtained from two self-similar groups $H \normal G$.
For certain choices of $H$ and $G$, we can ensure that the $G_H$ groups have positive fixed-point proportion.
However, we cannot simply apply the $G_H$ group construction to the groups $H_1$ coming from \cite{GSgroups} as they may not be normalised by the groups $G = \gen{H_1, R}$ with which we want to extend  $H_1$.
Instead, we construct a $\itsemidi{S}$ group normalised by $R$ of arbitrary Hausdorff dimension and apply the $G_H$ construction to obtain our $H_2$.
For this reason, we have to restrict to the 3-adic tree for technical reasons.

\textit{Organisation.}
In Section \ref{sec:background}, we give some background on groups acting on rooted trees.
In Section \ref{section:shiftedssf}, we introduce the new notion of shifted super-strongly fractal groups, prove the characterisation via probabilistic independence in Theorem \ref{thm:shiftedidp}, and utilise this result to prove Theorem \ref{thm:FPPzero}.
We dedicate Section \ref{section:zeroFPPgps} to showing the existence of $H_1$ in Theorem \ref{thm:idphdimFPP}.
To this end, we introduce the notion of Hausdorff dimension and the $\itsemidi{S}$ groups.
Lastly, Section \ref{section:posFPPgps} is focused on the construction of $H_2$ in Theorem \ref{thm:idphdimFPP}.
For that, we introduce the notion of $G_H$ groups and bad monodromy, and then we construct $\itsemidi{S}$ groups which can be finitely extended to a $G_H$ group with positive fixed-point proportion.

\textit{Acknowledgement.}
This paper is a continual work from my Bachelor's thesis under the supervision of Jorge Fariña-Asategui at Lund University.
I would like to especially thank Jorge for suggesting this problem along with many invaluable insights, encouraging me to write this paper, and advising me throughout the writing process.
I would also like to thank Anitha Thillaisundaram and the Centre for Mathematical Sciences, Lund University, for inviting me to give a seminar talk on this paper.
And lastly, I would like to thank my doctoral advisor, Codina Cotar, for reviewing the introduction of this paper.

\section{Background}
\label{sec:background}
\subsection{Groups acting on rooted trees}
Let $T$ be an \textit{infinite rooted tree} with the root $\emp$.
The distance of a vertex $v \in T$ from the root is denoted by $|v|$.
The set of vertices at distance $n \geq 0$ from the root forms the \textit{$n$th level} $\mc{L}_n$.
Furthermore, we impose that $T$ is \textit{spherically homogeneous}, i.e. every vertex at the same level has the same number of immediate descendants.
We also require that every vertex of $T$ has at least two descendants.
A tree is said to be \textit{bounded} if the sequence $\{\#\mc{L}_n / \#\mc{L}_{n-1}\}_{n \geq 1}$ is bounded.
Furthermore, a tree is \textit{regular} if the sequence $\{\#\mc{L}_n / \#\mc{L}_{n-1}\}_{n \geq 1}$ is constant; if the sequence is constantly equal to $d$, we call the tree the \textit{$d$-adic tree}.
The finite subtree in $T$ consisting of the vertices at distance at most $n$ is called the \textit{$n$th truncated tree}~$T^n$.
For a vertex $v \in T$, the \textit{subtree rooted at $v$} consists of the root $v$ and vertices below it, and is denoted by~$T_v$.
We can describe the vertices in $T$ as words in finite alphabets where each subword in a word is a vertex from the subtree rooted at the preceding letter and the empty word is the root $\emp$ of $T$, that is, the word $v_1v_2 \dotsb v_n$ representing the vertex in $T$ which corresponding to the vertex $v_n \in T_{v_1 \dotsb v_{n-1}}$.
We denote by $\partial T$ the set of infinite rooted paths in~$T$ and call it the \textit{space of ends} of $T$.

The \textit{full automorphism group} $\Aut(T)$ is the group consisting of all root-fixing automorphisms of~$T$.
Let $G \subgp \Aut(T)$ from now on.
We denote by $\st_G (v)$ and $\St_G (n)$ the pointwise stabiliser of a vertex $v \in T$ and a level $n \geq 0$ in $G$, respectively.
We drop the subscript for the group when $G = \Aut(T)$.

For $1 \leq n \leq \infty$, a vertex $v \in T$ and $g \in G$, the \textit{section of $g$ at $v$ of depth $n$} is the unique automorphism 
$g|^n_v \in \Aut(T^n_v)$ such that
\[
    (vw)^g = v^g w^{g|^n_v}
\]
for all $w \in T^n_v$.
When $n = 1$, we say $g|^1_v$ is the \textit{label} of $g$ at $v$. 
We simply write $g|_v$ when $n = \infty$.
We note that
\[
(gh)|^n_v = (g|^n_v) (h|^n_{v^g}) 
\quad \text{and} \quad 
g^{-1}|^n_{v^g} = (g|^n_v)^{-1}.
\]

For a vertex $v \in T$ and $1 \leq n \leq \infty$, we define $\varphi^n_v: \Aut(T) \rarw \Aut(T^n_v)$ via 
\[
    \varphi^n_v (g) := g|^n_v.
\]
The restriction of $\varphi^n_v$ to a subgroup of $\st_G (v)$ is a homomorphism.
When $v = \emp$, we write $\pi_n$ for~$\varphi^n_v$.
The restriction of $\pi_n$ to any subgroup $G \subgp \Aut(T)$ is a homomorphism onto $\pi_n (G) \iso G/\St_G (n)$.
For any $v \in T$, we write $\ker \varphi_v^n$ for the kernel of $\varphi_v^n$ restricted to $\st_G (v)$, i.e. \[
\ker \varphi_v^n := \{g \in \st_G (v): g |_v^n = 1_n\}.
\]

We call a subset $A \subsett \gen{\varphi_v^n (G)} \leq \Aut(T_v^n)$ a set of \textit{$n$-patterns}. 
For any set $A$ of $n$-patterns in a group $\gen{\varphi_v^n (G)} \leq \Aut(T_v^n)$ acting on $T_v^n$, the set 
\[
    C_A^v := \{g \in G : g |_v^n \in A\} \subsett G \leq \Aut(T_v)
\] 
is called the \textit{cone over $A$ in $G$}.
We write $C_A$ instead of $C_A^{\emp}$ for simplicity. 
Note also that $C_{G_n} = G$ and $C_{1_n} = \St_G (n)$ for all $n \geq 0$.

We equip $\Aut(T)$ with the \textit{congruence topology}, i.e. the profinite topology generated by the filtration of level stabilisers $\{\St(n)\}_{n \geq 0}$. 
Thus the closure of $G \subgp \Aut(T)$ is profinite and admits a unique Haar probability measure $\mu_G$.
We denote by $\obar{S}$ the closure of $S \subsett \Aut(T)$ with respect to the congruence topology.
Note that the map $\varphi^n_v$ is continuous for each $v \in T$ and $n \geq 1$.

When $T$ is a spherically homogeneous tree, we can define the continuous isomorphism 
\[
    \psi: \Aut(T) \to \prod_{v \in \mc{L}_1}\Aut{T_v} \semidi \Sym{\mc{L}_1}
\]
given by $\psi(g) = (g|_v)_{v \in \mc{L}_1} \cdot \pi_1(g)$, where $\Sym{\mc{L}_1}$ is equipped with the discrete topology.

\subsection{Properties of groups acting on rooted trees}
We say that a group $G \subgp \Aut(T)$ is \textit{level-transitive} if, for all $v, w \in T$ at the same level, there exists $g \in G$ such that $v^g = w$ .
Suppose for the following two definitions that $T$ is a regular rooted tree.
Observe that we can identify $T_v$ with $T$ for any $v \in T$ and thus $\varphi_v$ can be seen as a self-map of $\Aut(T)$.
A group $G \subgp \Aut(T)$ is \textit{self-similar} if for all $v \in T$ we have
\[
    \varphi_v (G) \subsett G.
\]
Self-similarity was introduced by Nekrashevych; see \cite{selfsimilar}.
Furthermore, a group is said to be \textit{super-strongly fractal} if $G$ is level-transitive, self-similar, and for all $v \in T$ we have
\[
    \varphi_v (\St_G (|v|)) = G.
\]

For a vertex $v \in T$, the \textit{rigid vertex stabiliser} $\ristt_G(v)$ is the subgroup of $G$ consisting of automorphisms $g \in \st_G (v)$ such that $g|^1_w = 1$ whenever $w$ is not below $v$.
Next, for any $n \geq 0$, the \textit{$n$th rigid level stabiliser} $\Rist_G(n)$ is the product of all the rigid vertex stabilisers of vertices $v$ at level $n$.
We say that $G$ is a \textit{branch} group if~$G$ is level-transitive and all the rigid level stabilisers have finite index in $G$.

Let $\Sym{d}$ denote the symmetric group of $d$ elements.
For the $d$-adic tree $T$, the \textit{iterated wreath product} $W_H$ of $H \subgp \Sym{d}$ is given by
\[
    W_H := \{g \in \Aut(T): g|^1_v \in H \; \text{for all} \; v \in T\}.
\]
Alternatively, the iterated wreath product $W_H$ can also be defined as $\liminv H \wr \overset{n}{\dotsb} \wr H$.
We shall write $W_d$ for $W_{\gen{(1 \; 2 \; \dotsb \; d)}}$.

\section{Shifted super-strongly fractal groups}
\label{section:shiftedssf}
In this section, we introduce the notion of shifted super-strong fractality as a generalisation of super-strong fractality.
We show that this generalisation gives a complete characterisation of the probabilistic independence introduced by Fariña-Asategui in \cite{Paper1}.
Then, we use this probabilistic independence to prove Theorem \ref{thm:FPPzero}.

We let $T$ denote a spherically homogeneous rooted tree, not necessarily regular, throughout this section.

\subsection{Shifted super-strongly fractal groups}
For $G \subgp \Aut(T)$, we denote by $G_v$ the subgroup of $\Aut(T_v)$ given by
\[
    G_v := \obar{\gen{\varphi_v (G)}}.
\]

\begin{definition}[Shifted super-strongly fractal]
    A group $G \subgp \Aut(T)$ is said to be \textit{shifted super-strongly fractal} if
    \[
        \varphi_v (\St_G (|v|)) = \varphi_v (G)
    \]
    for all $v \in T$.
\end{definition}

Shifted super-strong fractality was first defined by the author in his Bachelor's thesis, along with the notion of shifted fractality; see \cite{DanthaiThesis}*{Definition 5.1}.

\begin{remark}
    Suppose that $G$ is a closed subgroup of $\Aut(T)$.
    As $\varphi_v$ is a continuous homomorphism when restricted to the closed subgroup $\St_G (|v|)$ for any vertex $v \in T$, the image $\varphi_v (G)$ is a closed subgroup of $G_v$ when $G$ is shifted super-strongly fractal.
    Hence, we have
    \[
        G_v = \varphi_v (G).
    \]
    Although we do not require $T$ to be regular, when it is, each super-strongly fractal group is shifted super-strongly fractal since $G =\varphi_v (\St_G (| v |)) \subsett \varphi_v (G) \subsett G$.
\end{remark}

Super-strong fractality is closely linked to probabilistic independence, as shown in \cite{Paper1}*{Lemma 4.1(ii)}.
In fact, this result is preserved under the shifted super-strong fractality assumption.
We omit the proof here as it is analogous to the super-strongly fractal version in \cite{Paper1} and the proof can be viewed in author's Bachelor's thesis.

\begin{lemma}[see \cite{DanthaiThesis}*{Lemma 5.5}]
Let $G \leq \Aut(T)$ be shifted super-strongly fractal $n , m \geq 1$, and a vertex $v \in T$ at level $n$.
Then
\[
\# \varphi_{\emp}^{n + m} 
    \left(C_A \cap (\varphi_v)^{- 1}(C_B^v)\right) 
= \# A \cdot \# B \cdot 
    | \St_G (n) \cap \ker \varphi_v^m : \St_G (n + m)|
\] 
for any sets of $n$-patterns $A \subsett \pi_n (G)$, and a set of $m$-patterns $B \subsett \pi_m (G_v)$. \label{lem:firstshftssf}\end{lemma}

The following result establishes that probabilistic independence can be obtained from shifted super-strong fractality, generalising \cite{Paper1}*{Lemma 4.2}.
Moreover, shifted super-strong fractality is in fact equivalent to probabilistic independence.

\begin{theorem}
\label{thm:shiftedidp}
    Let $G \leq \Aut(T)$ be a closed subgroup. 
    Then $G$ is shifted super-strongly fractal if and only if for any $n , m \geq 1$ and any vertex $v \in T$ at level $n$, we have 
    \[
        \mu_G (C_A \cap (\varphi_v)^{- 1}(C_B^v)) 
        = \mu_G (C_A) \cdot \mu_{G_v} (C_B^v),
    \] 
    for any sets $A \subsett \pi_n (G)$ of n-patterns and $B \subsett \pi_m(G_v)$ of m-patterns. 
\end{theorem}

\begin{proof}
We omit the proof of the forward direction as it can be deduced in the same manner as that of \cite{Paper1}*{Lemma 4.2}; see \cite{DanthaiThesis}*{Lemma 5.6}.

For the converse, we start by showing that $\mu_{G_v} (\varphi_v (\St_G \left(n\right))) = 1$. 
For any~$m \geq~1$, we set $B_m := \varphi_v^m (\St_G (n))$. 
Observe that $\{C_{B_m}^v\}_{m \geq 1}$ is a descending sequence and 
\begin{align*}
    \interbig_{m \geq 1} C_{B_m}^v  
        &= \{h \in G_v 
            : h |_{v}^m \in \varphi_v^m (\St_G (n)) 
            \;\text{for all} \; m \geq 1 \} \\
         & = \{h \in G_v : h = h |_{v} \in \varphi_v (\St_G (n)) \} \\
         & = \varphi_v (\St_G(n))),
\end{align*} 
where the second equality holds because $G_v$ is closed, and thus compact, with respect to the congruence topology in $\Aut(T_v)$.
For $A \mathrel{:=} 1_n$, we have 
\[
    C_A = \St_G (n) \subsett (\varphi_v)^{- 1} (\varphi_v (\St_G (n))).
\]
We conclude that 
\begin{align*}
    \mu_{G_v} \left(\varphi_v \left(\St_G \left(n\right)\right)\right) 
        & = \mu_{G_v} \left(\interbig_{m \geq 1} C_{B_m}^v\right) \\
         & = \lim_{m \rarw \infty} \mu_{G_v} \left(C_{B_m}^v\right) \\
         & = \lim_{m \rarw \infty} \mu_G \left(C_A \cap \left(\varphi_v\right)^{- 1}\left(C_{B_m}^v\right)\right) / \mu_G \left(C_A\right) \\
         & = \mu_G \left(\interbig_{m \geq 1} C_A \cap \left(\varphi_v\right)^{- 1}\left(C_{B_m}^v\right)\right) / \mu_G \left(C_A\right) \\
         & = \mu_G \left(C_A \cap \left(\varphi_v\right)^{- 1} \left(\varphi_v \left(\St_G \left(n\right)\right)\right)\right) / \mu_G \left(C_A\right) \\
         & = \mu_G \left(C_A\right) / \mu_G \left(C_A\right) 
         = 1.
\end{align*} 

We now obtain that $\mu_{G_v}$-almost every element of $G_v$ belongs to $\varphi_v \left(\St_G \left(n\right)\right)$. As $\varphi_v \left(\St_G \left(n\right)\right)$ is a continuous image of a compact set, it is compact in $G_v$. The group $G_v$ is compact and so $\varphi_v \left(\St_G \left(n\right)\right)$ is a closed subgroup in $G_v$. 
It follows that~$\varphi_v \left(\St_G \left(n\right)\right)$ is open with index $| G_v : \varphi_v (\St_G (n))| = 1 / \mu_{G_v} (\varphi_v (\St_G(n))) = 1$. 
Hence, 
\[
    \varphi_v \left(\St_G \left(n\right)\right) = G_v .
    \qedhere
\]
\end{proof}

\subsection{Fixed-point proportion}
Let $G \subgp \Aut(T)$, we define the \textit{fixed-point proportion} $\FPP(G)$ as
\[
    \FPP(G) := \lim_{n \rarw \infty} 
        \frac{\# \{g \in \pi_n(G): g \; \text{fixes at least one vertex in $\mc{L}_n$}\}}{|\pi_n (G)|}.
\]
Let us denote the set in the numerator as $F_n$.
The above limit is well defined due to the monotone convergence theorem as
\[
    \frac{\#F_{n+1}}{|\pi_{n+1}(G)|} 
    \leq \frac{\#F_{n+1} \cdot |\pi_{n+1}(\St_G (n))|}{|\pi_{n+1}(G)|}
    = \frac{\#F_{n+1}}{|\pi_{n}(G)|}
    \leq \frac{\#F_{n}}{|\pi_{n}(G)|}.
\]
The fixed-point proportion of a group $G$ coincides with that of its closure $\obar{G}$ in~$\Aut(T)$, since the fixed-point proportion depends only on the congruence quotients~$\pi_n (G)$.
Alternatively, for a closed subgroup $G$, the fixed-point proportion can be described via the Haar probability measure:
\[
    \FPP(G) 
    = \mu_G (\{g \in G : g \;\text{fixes an end in $\partial T$}\}).
\]

The \textit{fixed-point process} of a closed subgroup $G$ is a non-negative stochastic process $\{X_n\}_{n\geq 1}$ where the random variables  $X_n : G \rarw \NN \union \{0\}$ are given by 
\[
    X_n (g) := \# \{v \in \mc{L}_n : v^g =v \}.
\]
Note that
\[
    \FPP(G) 
    = \mu_G \left(\lim_{n \rarw \infty} X_n > 0\right)
    = 1 - \mu_G \left(\lim_{n \rarw \infty} X_n = 0\right) .
\]

A real stochastic process $\{Y_n\}_{n \geq 1}$ defined over a common probability space $(X, \mu)$ is called a \textit{martingale} if for all $n \geq 1$ we have:
\begin{enumerate}
    \item $\EE(Y_n) < \infty$;
    \item $\EE(Y_n \; | \; Y_1 = t_1, \dotsc, Y_{n-1} = t_{n-1}) = t_{n-1}$,
\end{enumerate}
for every $t_1, \dotsc, t_{n-1} \in \RR$ satisfying
\[
\mu(Y_1 = t_1, \dotsc, Y_{n-1} = t_{n-1}) > 0.
\]

Our main application of martingales comes from Doobs martingale convergence theorem:
\begin{theorem}
\label{thm:Doobsmartingale}
    If $\{Y_n\}_{n \geq 1}$ is a non-negative martingale, then the limit 
    \[
        \lim_{n \rarw \infty} Y_n \left(g\right)
    \] 
    exists almost everywhere with a finite value. 
\end{theorem}

The following theorem gives a sufficient condition for the fixed-point process to converge to zero with probability one.

\begin{lemma}
\label{lem:fppaezero}
Let $G \leq \Aut(T)$ be a closed subgroup. Assume that:

 \begin{enumerate}
     \item the fixed-point process $\left\{X_n\right\}_{n \in \mathbb{N}}$ of $G$ is a martingale; 
     \item for any $r \geq 1$, there exist $\varepsilon > 0$ and $m \geq 1$, both depending on $r$, such that for all $n , k \geq 1$, we have
     \[ \mu(X_{n + k m} = r \; | \; X_n = r, \; X_{n + m} = r, \dotsc, \; X_{n +\left(k - 1\right) m} = r) \leq 1 -\varepsilon. \]
 \end{enumerate}
Then, the fixed-point process of $G$ is eventually zero for almost every $g \in G$. 
\end{lemma}

\begin{proof}
Condition (i) ensures that the fixed-point process converges to some $r \geq 0$ almost surely. 
Suppose that there exists $m$, depending on $\varepsilon$, as in (ii).
For each $n \geq 1$, let us set~$B_l := \{g \in G : X_{n + l m} (g) = r\}$.
Then, we observe that 
\[
    A_n \subsett \interbig_{l \geq 0} B_l,
\] 
where $A_n := \{g \in G : X_j (g) = r \; \text{for} \; j \geq n \;\text{but} \; X_{n - 1} (g) \neq r\}$. 
Recall the following formula for measurable sets $A , B , C \subsett G$ with $A \inter B \inter C$ having a positive measure:
\begin{align*}
    \mu_G \left(A \cap B \cap C\right) 
    & = \mu_G \left(A \; | \; B \cap C\right) \cdot \mu_G \left(B \; | \; C\right) \cdot \mu_G \left(C\right) \\
    &\leq \mu_G \left(A \; | \; B \cap C\right) \cdot \mu_G \left(B \; | \; C\right).
\end{align*} 
Thus, we obtain 
\begin{align*}
    \mu_G \left(A_n\right) 
    &\leq \mu_G \left(\interbig_{l \geq 0} B_l\right) 
        \leq \mu_G \left(\interbig_{l = 0}^k B_l\right) \\
     &\leq \prod_{l = 1}^k 
        \mu_G \left(B_l \; | \; B_0 \cap \dotsc \cap B_{l - 1}\right) \\
     &\leq \left(1 -\varepsilon\right)^k
\end{align*} 
for any $k, n, r \geq 1$ in the case where $\mu_G \left( \interbig_{l=1}^{k} B_l \right)>0$.
The above inequality holds trivially when $\mu_G \left( \interbig_{l=1}^{k} B_l \right)=0$.
As $k$ can be taken arbitrarily large, then $\mu_G \left(A_n\right) = 0$. 
Thus,
\[
    \mu_G \left( \lim_{n \rarw \infty} X_n = r\right) 
    = \mu_G \left(\disjointunion_{n \geq 1} A_n\right) 
    = \sum_{n \geq 1} \mu_G (A_n) 
    = 0,
\] 
when $r \geq 1$. Hence, $\mu_G(\lim_{n \rarw \infty}{X_n}=0)=1$
\end{proof}

\begin{remark}
\textnormal{
    The above result was originally proven for a weaker assumption for~(ii).
    Jones first showed in \cite{FPPzeroae}*{pages 128-129} that under the weaker assumptions, the fixed-point proportion of an iterated wreath product is zero. 
    A general proof by Fariña-Asategui and Radi for groups acting on regular rooted trees can be found in \cite{Paper2}*{Theorem 3.2}; this proof can be easily generalised to non-regular trees as shown by the author in \cite{DanthaiThesis}*{Theorem 6.2}.
    In this paper, we choose to present an alternative version with a stronger condition for (ii) wtih a simpler proof, whilst remaining applicable for the proceeding results.
    }
\end{remark}

The class of groups acting on a regular rooted tree whose fixed-point processes are martingales is completely classified in \cite{martingaleonelevel}*{Theorem 5.7} by Bridy, Jones, Kelsey, and Lodge. 
A careful check at the proof of \cite{martingaleonelevel}*{Theorem 5.7} shows that the proof works for any spherically homogeneous rooted tree; see \cite{DanthaiThesis}*{Theorem 6.3} for the modified proof. Thus we have the following:

\begin{corollary}
\label{cor:fppismart}
    Let $G \leq \Aut(T)$ be a closed subgroup. 
    Then, the fixed-point process of $G$ is a martingale if and only if for all $n \geq 0$, the level stabiliser $\St_G (n)$ acts on~$T_v^1$ transitively for any $v \in \mathcal{L}_{n}$. 
\end{corollary}

For shifted super-strongly fractal groups, the condition in Corollary \ref{cor:fppismart} is equivalent to level transitivity:

\begin{lemma}
\label{lem:leveltrans}
    Let $G \leq \Aut(T)$ be shifted super-strongly fractal. Then the following are equivalent: 
     \begin{enumerate}
         \item $G$ is level-transitive;
         \item for every $n \geq 0$, the $n$th level stabiliser $\St_G (n)$ acts level-transitively on $T_v$ for every~$v \in \mc{L}_n$;
         \item for every $n \geq 0$, the $n$th level stabiliser  $\St_G (n)$ acts transitively on $T_v^1$ for every~$v \in \mc{L}_n$.
     \end{enumerate}
\end{lemma}

\begin{proof}
    Suppose that $G$ is level-transitive. 
    Fix $n \geq 0$, and a vertex $v$ at level $n$. 
    Then for any two vertices $u, w \in T_v$ at the same level, there exists $g \in G$ such that $\left(v u\right)^g = v w$. 
    Thus $g$ stabilises the vertex $v$ and $g_v : u \mapsto w$. 
    As $G$ is shifted super-strongly fractal, there exists $h \in \St_G(n)$ such that $\varphi_v (h) = \varphi_v (g)$. 
    Hence (i) implies (ii).
    It is trivial that (ii) implies (iii). 
    Lastly, assuming (iii), we will prove that $G$ is transitive on every level by induction on the level $n$. 
    It is plain that $G = \St_G (0)$ acts transitively on level $1$. Suppose that $G$ acts transitively on levels $1, 2, \dotsc, n - 1$, and let $v_1 u, v_2 w$ be any two vertices at level $n$ in $T$ with $v_1$ and $v_2$ at level $n - 1$. 
    By induction, there exists $g \in G$ sending $v_1$ to $v_2$, and so $u^{g |_{v_1}} \in T_{v_2}^1$. 
    Now, by (iii), we may pick $h \in \St_G(n - 1)$ that sends $u^{g |_{v_1}}$ to $w \in T_{v_2}^1$. 
    Hence, the transitivity of~$G$ on level $n$ follows from 
    \[
    (v_1 u)^{g h} = (v_1^g u^{g |_{v_1}})^h = (v_2 u^{g |_{v_1}})^h = v_2 (u^{g |_{v_1}})^h = v_2 w .
    \qedhere
    \] 
\end{proof}

Thus it follows that:
\begin{corollary}
\label{cor:fppismartingale}
    If $G \leq \Aut(T)$ is closed, shifted super-strongly fractal, and level-transitive, then its fixed point process $\left\{X_n\right\}_{n \in \mathbb{N}}$ is a martingale. 
\end{corollary}

Let $T$ be a bounded tree with $d_n := \# \mc{L}_n / \# \mc{L}_{n-1}$ for each $n \geq 1$. 
We say that the $d$-adic tree $\obar{T}$ is the \textit{regular completion} of a bounded tree $T$ if $d = \max d_n$. 
Furthermore, we note that $T$ can be embedded as a rooted subtree of $\bar{T}$. 
Hence, the full automorphism group $\Aut(T)$ continuously embeds into $\Aut(\obar{T})$ as a compact subgroup; see \cite{DanthaiThesis}*{Theorem 6.8}.
\begin{proof}[Proof of Theorem 1]
    As $\FPP(G) = \FPP(\obar{G})$, we may assume that $G$ is a closed subgroup of $\Aut(T)$. 
    It suffices to show that the fixed-point process of $G$ is eventually zero for almost every $g \in G$, i.e. $\mu_G (\lim_{n \rarw \infty} X_n = 0) = 1$; we turn to Lemma~\ref{lem:fppaezero} for this.
    
    Condition (i) of Lemma~\ref{lem:fppaezero} is fulfilled by Lemma~\ref{cor:fppismartingale}. 
    For condition (ii), let us fix any $r \geq 1$, and choose $m:= \left\lceil \log_2 (r)\right\rceil + 1$ depending only on $r$. 
    Now, for any $n, k \geq 1$, we set $m' = n + (k-1)m$.
    Consider the subset $A_{m'}$ of~$m'$-patterns defined by
    \begin{align*}
        A_{m'} = \{g \in \pi_{m'} (G) : g \; \text{has} \; r \; \text{fixed points at level $n+lm$ for $1 \leq l \leq k-1$}\}.
    \end{align*}

    For any $a\in A_{m'}$, there exists a vertex $v_a \in \mathcal{L}_{m'}$ fixed by $a$ as $r \geq 1$. By Theorem~\ref{thm:shiftedidp}, we obtain that 
    \begin{align*}
            \mu_G (C_{\{a\}} \cap (\varphi_{v_a})^{- 1} (C_{1_{m}}^{v_a})) 
             = \mu_G (C_{\{a\}}) \cdot \mu_{G_{v_a}} (C_{1_{m}}^{v_a})
             = \mu_G (C_{\{a\}}) \cdot |\pi_{m} (G_{v_a}) |^{- 1} ,
    \end{align*}

    as $G_{v_a} = \varphi_{v_a} (G) \leq \Aut(T_{v_a})$ and $1_{m} = \{1\} \leq \pi_{m} (G_{v_a})$. 
    The shifted super-strong fractality of $G$ yields that $G_{v_a} = \varphi_{v_a} (\St_G (m'))$. 
    Observe that $\varphi_v^m (\St_G (m')) \leq \varphi_v^m (\operatorname{St}(m')) = \Aut(T_v^m)$ for any vertex~$v$ at level $m'$. As $\Aut(T)$ can be embedded into $\Aut(\obar{T})$, we see that 
    \[
    |\pi_{m} (G_{v_a}) | 
    = |\varphi_{v_a}^m(\St_G (m'))| 
    \leq |\Aut(T_{v_a}^m)| 
    \leq |\Aut(\obar{T}_{v_a}^m)| 
    = d^{m} .
    \] 
    We fix $\varepsilon:= d^{- m}$, which only depends on $m$ and thus on $r$.
    
    Now, for every $a \in A_{m'}$, each element $g \in C_{\{a\}} \cap (\varphi_{v_a})^{- 1} (C_{1_{m}}^{v_a})$ satisfies both that $X_{n + km} (g) \geq d_{n + (k-1)m +1} \dotsb d_{n + km} \geq 2^m > r$ and $X_{n+lm} (g) = r$ for all $1 \leq l \leq k-1$. 
    Therefore, 
    \begin{align*}
        \mu_G (X_{n + km} = r \; | \; &X_{n + m} = r, \dotsc, X_{n + (k-1)m} = r)\\ 
         & = 1 - \mu_G (X_{n + km} \neq r \; | \; X_{n + m} = r, \dotsc, X_{n + (k-1)m} = r) \\
         &\leq 1 - \mu_G (X_{n + km} > r \; | \; X_{n + m} = r, \dotsc, X_{n + (k-1)m} = r) \\
         & = 1 - \frac{\mu_G (X_{n + km} > r , X_{n + m} = r, \dotsc, X_{n + (k-1)m} = r)}{\mu_G (X_{n + m} = r, \dotsc, X_{n + (k-1)m} = r)} \\
         &\leq 1 - \frac{\mu_G (\disjointunion_{a \in A_{m'}} C_{\{a\}} \cap (\varphi_{v_a})^{- 1} (C_{1_{m}}^{v_a}))}{\mu_G (C_{A_n})} \\
         & = 1 - \frac{\sum_{a \in A_{m'}} \mu_G (C_{\{a\}} \cap (\varphi_{v_a})^{- 1} (C_{1_{m}}^{v_a}))}{\mu_G (C_{A_{m'}})} \\
         & = 1 - \frac{\sum_{a \in A_{m'}} \mu_G (C_{\{a\}}) \cdot |\pi_{m} (G_{v_a}) |^{- 1}}{\mu_G (C_{A_{m'}})} \\
         &\leq 1 - \frac{\sum_{a \in A_{m'}} \mu_G (C_{\{a\}}) \cdot \varepsilon}{\mu_G (C_{A_n})} \\
         & = 1 - \frac{\mu_G (\disjointunion_{a \in A_n} C_{\{a\}}) \cdot \varepsilon}{\mu_G (C_{A_{m'}})} = 1 - \varepsilon .
    \end{align*}
    
    Hence, the condition (b) in Lemma~\ref{lem:fppaezero} is fulfilled with $m := \left\lceil \log_2(r)\right\rceil+ 1$ and $\varepsilon := d^{- m}$, as they are both independent of $n$ and $k$. 
\end{proof}

\section{Zero fixed-point proportion branch groups with varying Hausdorff dimension}
\label{section:zeroFPPgps}

In this section, we show the existence of zero fixed-point proportion branch groups with varying Hausdorff dimension.
First, we introduce the Hausdorff dimension for groups acting on rooted trees.
Then, we recall the construction of $\itsemidi{S}$ groups of Fariña-Asategui in \cite{GSgroups}.
We show that all $\itsemidi{S}$ groups are shifted super-strongly fractal, thus Theorem~\ref{thm:FPPzero} together with \cite{GSgroups}*{Theorem A(iv)} yield $H_1$ in Theorem~\ref{thm:idphdimFPP}.
Throughout this section, we let $p$ be a prime and $T$ be the $p$-adic tree.

\subsection{Hausdorff dimension.}
Since $\Aut(T)$ is a countably-based profinite group, it is metrizable and thus can be equipped with Hausdorff measures. 
Barnea and Shalev have shown in \cite{hdimlwbox} that the Hausdorff dimension of its closed subgroups coincides with the lower box-dimension; see also \cite{hdim_Galois_orbit}.
In our context, the most natural metric on $\Aut(T)$ is the one induced by the level stabilisers.
With respect to this metric, the formula for the Hausdorff dimension of a closed subgroup $G \subgp \Aut(T)$ can be given as follows:
\[
    \hdim_{\Aut(T)}{(G)} = 
    \liminf_{n \rarw \infty}
        {
        \frac{\log{\pi_n(G)}}{\log{\pi_n(\Aut(T))}}
        }.
\]
For the closed subgroup $W_p$ of $\Aut(T)$, the limit of the above sequence of log-quotients also exists and is equal to $\log{p}/\log{p!}$; such subgroups where their Hausdorff dimensions exist as a regular limit are sometimes said to have \textit{strong Hausdorff dimensions}.
More generally, any self-similar group has strong Hausdorff dimension; see \cite{GSgroups}*{Theorem B, Proposition 1.1}.
This property allows us to derive the formula for the Hausdorff dimension of a closed subgroup $G \subgp W_p$ as follows:
\begin{align*}
    \hdim_{\Aut(T)} (G) 
    &= \liminf_{n \rarw \infty}
        {
        \frac{\log{\pi_n(G)}}{\log{\pi_n(W_p)}}
        \frac{\log{\pi_n(W_p)}}{\log{\pi_n(\Aut(T))}}
        }\\
    &= \liminf_{n \rarw \infty}
        {
        \frac{\log{\pi_n(G)}}{\log{\pi_n(W_p)}}
        \lim_{n \rarw \infty}
        \frac{\log{\pi_n(W_p)}}{\log{\pi_n(\Aut(T))}}
        }\\
    &= \hdim_{W_p}{(G)} \cdot \hdim_{\Aut(T)}{(W_p)}\\
    &= \hdim_{W_p}{(G)} \cdot \log{p}/\log{p!}.
\end{align*}
It is simple to see that the Hausdorff dimension is invariant up to a finite-index subgroup or extension.

\subsection{$\itsemidi{S}$ groups}

$\itsemidi{S}$ groups generalise iterated permutational wreath products acting on a regular rooted tree.
These groups are constructed as follows:
we need to choose a sequence of subgroups $\mc{S} =  \{S_n\}_{n \geq 0}$ such that each $S_n \subgp \St(n)$ consists of finitary automorphisms of depth $n+1$, i.e. for every $s \in S_n$ we have $s|^1_v = 1$ if $|v| \ne n$.
We then construct the group $\itsemidi{S}$ as the iterated semidirect product $\dotsb \semidi S_1 \semidi S_0$.
To do so, let $S_0 \subgp \Aut(T)$ be a subgroup without further restrictions and define $A_0:= S_0$.
For $n \geq 1$, we choose $S_n$ such that $S_n$ is normalised by $A_{n-1}$, i.e. $A_{n-1} \subgp N_{\Aut(T)}(S_n)$. 
Then we define the subgroup $A_n := S_n \semidi A_{n-1}$.

We construct a profinite group $\itsemidi{S} \subgp \Aut(T)$ as the closure of $\pres{A_n}{n \geq 0}$ in~$\Aut(T)$, i.e. as the inverse limit $\itsemidi{S} = \liminv A_n$ where the connection homomorphisms are the natural quotient maps $A_n \surj A_{n-1}$.
Since $A_n = S_n \semidi \dotsb \semidi S_0$, then we can think of $\itsemidi{S}$ as the iterated permutational semidirect product $\itsemidi{S} = \dotsb \semidi S_1 \semidi S_0$.

We see from the construction that $\St_{\itsemidi{S}} (n) = \dotsb \semidi S_{n+1} \semidi S_n$ and $\pi_n(\itsemidi{S}) = \itsemidi{S} / \St_{\itsemidi{S}} (n) = S_{n-1} \semidi \dotsb \semidi S_0 = A_{n-1}$ for every $n \geq 1$.
In other words, $\itsemidi{S} = \St_{\itsemidi{S}} (n) \semidi A_{n-1}$.
On the other hand, since $\itsemidi{S}$ is the topological closure of $\pres{A_n}{n \geq 0}$, each infinite product $\prod_{n \geq 0}{s_n}$ with $s_n \in S_n$ converges in $\Aut(T)$ to the element $s \in \itsemidi{S}$ where $s|^1_v = s_n|^1_v$ for every vertex $v$ at level $n$ for~$n \geq 0$.
Therefore $\itsemidi{S} = \prod_{n \geq 0} S_n$.

To resolve Theorem~\ref{thm:idphdimFPP}, we heavily rely on the following constructive result in \cite{GSgroups}:
\begin{theorem}[see \cite{GSgroups}*{Theorem A(iv)}]
\label{thm:selfsimbranchhdim}
    For each $\alpha \in [0,1]$ there exists a self-similar branch $\itsemidi{S}$ subgroup of $W_p$ such that 
    \[
        \hdim_{W_p}{(\itsemidi{S})} = \alpha.
    \]
\end{theorem}

\subsection{Branch groups with zero fixed-point proportion}
\label{sec:branchFPPzero}
Now, we show that every $\itsemidi{S}$ group is shifted super-strongly fractal.

\begin{lemma}
\label{lem:GSshiftedssf}
    Every $\itsemidi{S}$ group is shifted super-strongly fractal. 
\end{lemma}

\begin{proof}
    Let $\itsemidi{S} \leq \Aut(T)$. 
    We will show that for each $g \in \itsemidi{S}$ and $v \in T$, there exists an element $\tld{g} \in \St_{\itsemidi{S}} (|v|)$ such that $\varphi_v (\tld{g}) = \varphi_v (g).$
    
    Set $|v| = k$ and let 
    \[
    g = \prod_{n \geq 0} g_n = g_0 g_1 \dotsb
    \]
    with $g_n \in S_n$ for each $n \geq 0$. 
    Set 
    \[
    h := \prod_{n = 0}^{k - 1} g_n \in A_{k - 1}.
    \]
    On the other hand, we have $h^{- 1} g \in \dotsb \semidi S_{k + 1} \semidi S_k = \St_{\itsemidi{S}}(k)$. 
    Since $A_{k - 1} \leq N_{\Aut(T)}(\St_{\itsemidi{S}}(k))$, we obtain $g = h h^{-1} g = \tld{g} h$ for some $\tld{g} \in \St_{\itsemidi{S}} (k)$. 
    Hence, 
    \[
    \varphi_v (g) = \varphi_v (\tld{g} h) = \varphi_v (\tld{g}) \cdot \varphi_{v^g} (h) = \varphi_v (\tld{g}) \cdot 1 = \varphi_v (\tld{g}).
    \] 
    Therefore, $\itsemidi{S}$ is shifted super-strongly fractal.
\end{proof}

\begin{proof}[Proof of Theorem \textnormal{\ref{thm:idphdimFPP}: the existence of $H_1$}]
    Let $\itsemidi{S}$ be a self-similar branch subgroup in Theorem \ref{thm:selfsimbranchhdim} with 
    \[
        \hdim_{\Aut(T)}(\itsemidi{S}) = \alpha
    \]
    for any $\alpha \in [0,\log{p}/\log{p!}]$. 
    Since $\itsemidi{S}$ is shifted super-strongly fractal and level-transitive, we get $\FPP(\itsemidi{S})= 0$ by Theorem \ref{thm:FPPzero}.
    Setting $H_1 = \itsemidi{S}$, we conclude the existence of $H_1$ in Theorem \ref{thm:idphdimFPP}.
\end{proof}

\section{Positive fixed-point proportion branch groups with varying Hausdorff dimension}
\label{section:posFPPgps}
In this section, we show the existence of positive fixed-point proportion branch groups with varying Hausdorff dimension.
We begin with the notion of the $G_H$ groups and bad monodromy introduced by Fariña-Asategui in \cite{GHgroups}.
We use this construction to construct $H_2$ in Theorem \ref{thm:idphdimFPP}.

\subsection{$G_H$ groups and bad monodromy} 
Let $1 \ne H \normal G \subgp \Aut(T)$ be self-similar subgroups. We define
\[
G_H := \{g \in G : (g|_v)(g|_w)^{-1} \in H \; \text{for any} \; v, w \in T\}.
\]
This $G_H$ is in fact a self-similar subgroup of $G$ containing $H$ as a normal subgroup, as shown in~\cite{GHgroups}*{Proposition 2.3}.
We note that this family of groups is a generalisation of the work of Radi in~\cite{GPQgroups}.

Now, let $H \normal G \subgp \Aut(T)$ be self-similar groups. Their action on $\mc{L}_1$, induces the short exact sequence 
\[
1 \rarw \pi_1 (H) \rarw \pi_1 (G) \rarw Q \rarw 1,
\]
for some $Q \subgp \Sym{3}$.
The group $G$ is said to have \textit{bad monodromy over $H$} if $\pi_1(G) = \pi_1(G_H)$ and there exists a nonempty collection $M \subsett Q$ of cosets of $\pi_1 (H)$ in $\pi_1 (G)$ such that each element in every coset in~$M$ has a (possibly distinct) fixed point in $\mc{L}_1$.
The following theorem in \cite{GHgroups} enables us to obtain a self-similar group with positive fixed-point proportion via bad monodromy:

\begin{theorem}[see \cite{GHgroups}*{Proposition 2.7}]
\label{thm:badmonodromyFPP}
    Let $1 \ne H \normal G \subgp \Aut(T)$ be self-similar subgroups, such that $G$ has bad monodromy over $H$ with $M$ and $Q$ as in the above definition. Then 
    \[ 
    \FPP(G_H) \geq \frac{\#M}{|Q|} > 0. 
    \]
\end{theorem}
Note that although these groups are required to be fractal in  \cite{GHgroups}, this condition is not used in the proof and can be weakened to self-similarity instead.

\subsection{Branch groups with positive fixed-point proportion}
Our goal is, given a group $H \subgp \Aut(T)$, to construct a finite group $R \subgp N_{\Aut(T)}(H)$ such that $H \semidi R$ is a self-similar level-transitive group which has positive fixed-point proportion.
We shall apply this construction with $H = \itsemidi{S}$.
However, we need a more subtle construction than the groups in Theorem \ref{thm:selfsimbranchhdim}, so we shall restrict $T$ to the $3$-adic tree and explicitly construct an appropriate $\itsemidi{S}$ group.
Indeed, we want to fix $R \subgp \Aut(T)$ and ask for $\itsemidi{S}$ to be $R$-invariant, which adds a strong restriction on the choice of the sequence $\mc{S} = \{S_n\}_{n\geq0}$.
We will choose $\itsemidi{S}$ as a subgroup of the iterated wreath product $W_3$ and let $R = \gen{g_a}$ where $g_a$ is given by
\[
    \psi(g_a) = (g_a,g_a,g_a)a
\]
and $a$ acts on the first level by switching the last two vertices, that is, $R \iso C_2$.

Observe that the group $R$ is chosen to be self-similar.
Hence, for the product $\itsemidi{S} \semidi R$ to be self-similar and level-transitive, we need $\itsemidi{S}$ to satisfy these conditions as well.
Let us introduce the following notations: we define $\prod_3 G := G \cross G \cross G$ as the direct product of $3$ copies of $G$ and let the monomorphism $D_3: G \to \prod_k G$ be the $3$-diagonal embedding given by
\[
    D_3(g):= (g, g, g)
\]
for each $g \in G$.
From \cite{GSgroups}, we have the following criteria for a $\itsemidi{S}$ group to be self-similar and level-transitive:

\begin{theorem}
    [see \cite{GSgroups}*{Proposition 4.1, Corollary 4.3}]
\label{thm:selfsimlvltransGS}
    A group $\itsemidi{S} \subgp \Aut(T)$ is:
    \begin{enumerate}
        \item self-similar if and only if $\psi (S_n) \subgp \prod_3 S_{n-1}$ for all $n \geq 1$;
        \item level-transitive if and only if for all $n \geq 1$ there exists a vertex $v$ at level $n$ such that $\varphi_v(S_n)$ acts transitively on $\{1, 2, 3\}$.
    \end{enumerate}
    In particular, a group $\itsemidi{S} \subgp W_p$ is self-similar and level-transitive if 
    \[ 
        D_{3^n}(S_{n-1}) \subgp \psi(S_n) \subgp \prod_3 S_{n-1}.
    \]
\end{theorem}

By \cite{GSgroups}*{Theorem B and Proposition 4.5} for a self-similar $\itsemidi{S}$ group, the Hausdorff dimension of $\itsemidi{S}$ in $W_3$ can be computed as
\[
        \hdim_{W_3}(\itsemidi{S}) =  1- \sum_{n=1}^\infty s_n(\itsemidi{S})/3^n,
\]
where $s_n(\itsemidi{S}) = \log_3 |\prod_3 S_{n-1}: \psi(S_n)|$.
The freedom to fix the Hausdorff dimension of a self-similar $\itsemidi{S}$ group is due to the construction of the sequence $\mc{S}$ in \cite{GSgroups}*{Lemma 5.2}, which allows $\{s_n(\itsemidi{S})\}_{n \geq 1}$ to be any $3$-base expansion.
In particular, if~$\{s_n(\itsemidi{S})\}_{n \geq 1}$ is the $3$-base expansion of $1-\alpha \in [0,1]$, then $\hdim_{W_3}(\itsemidi{S}) = 1 - (1-\alpha) = \alpha$ for any $\alpha \in [0,1]$.

Hence, we will follow the same strategy as in \cite{GSgroups}*{Lemma 5.2} to construct a self-similar level-transitive $\itsemidi{S}$ group $H$ with any Hausdorff dimension in $W_3$.
However, since $H$ must be invariant under conjugation by $R$, we cannot use the properties of $p$-groups to construct chains of normal subgroups and $S_n$ as in the original proof in \cite{GSgroups}; instead, we will provide an explicit construction of the chains that guarantees $R$-invariance too.
As in \cite{GSgroups}, we shall need the following:

\begin{lemma}[see \cite{GSgroups}*{Lemma 5.1}]
\label{lem:a-by-cpgp}
    Let $W = A\gen{x}$ where $A$ is an abelian normal subgroup.
    Then for any $N \subgp A$ normal in $W$ we have $|N:[N,W]| = |C_N(x)|$.
    In particular, for $W = \gen{\sigma} \wr \gen{\sigma}$ and $N \subgp \prod_3 \gen{\sigma}$ normal in $W$, we get $|N:[N,W]| = 3$.
\end{lemma}

Now, let us prove the main lemma:

\begin{lemma}
\label{lem:fractalchain}
    Let $\{\mu_n\}_{n \in \NN}$ be a $3$-base expansion.
    Then there exists a sequence $\mc{S}$ such that for every $n \geq 1$:
    \begin{enumerate}
        \item there exists an $A_{n-1}$-invariant subgroup $H_n$ of index $3$ in $S_n$ with $[S_n, A_{n-1}] \subgp H_n$ and $\prod_3 H_{n-1} \subgp \psi(H_n)$;
        \item we have $(\prod_3 H_{n-1})D_3(S_{n-1}) \subgp \psi(S_n) \subgp \prod_3 S_{n-1}$ with 
        \[
            |\prod_3 S_{n-1}: \psi(S_n)| = 3^{\mu_n};
        \]
        \item the subgroups $S_{n-1}$ and $H_{n-1}$ are $R$-invariant.
    \end{enumerate}
    Furthermore, the resulting group $\itsemidi{S}$ is self-similar, level-transitive, $R$-invariant, and 
    \[
        \hdim_{W_3}(\itsemidi{S}) = 1 - \sum_{n=1}^\infty \mu_n/3^n.
    \]
\end{lemma}
\begin{proof}
    First, we let $S_0 = A_0 := \psi^{-1}(\gen{\sigma})$ and set $H_0 := 1$; these groups are all clearly $R$-invariant.
    Now, we consider the following strictly decreasing chain of subgroups:
    \[
        1 
        < \psi(N_2) = D_3(S_0)
        < \psi(N_1) = D_3(S_0)\pres{(1,s,s^{-1})}{s \in S_0}
        < \psi(N_0) = \prod_3 S_0.
    \]
    These subgroups are clearly $\Sym{3}$-invariant and thus both $A_0$- and $R$-invariant.
    Note that $|N_0:N_k| = 3^k$.
    Therefore, we shall set $S_1:= N_{\mu_1}$.
    Since $|S_1:[S_1,A_0]| = 3$ by Lemma \ref{lem:a-by-cpgp}, we let $H_1:= [S_1, A_0]$ which conditions (i) and (ii).
    Condition (iii) now follows from $[S_1, A_0]^R = [S_1^R, A_0^R] = [S_1, A_0]$.

    By induction on $n \geq 1$, we have a subgroup $S_{n-1}$ normalised by both $R$ and $A_{n-2}$ and another subgroup $H_{n-1}$ satisfying the three conditions.
    We shall mimic the construction in the base case.
    For that, we consider the quotient
    \[
        Q := \psi^{-1}(\prod_3 S_{n-1})/\psi^{-1}(\prod_3 H_{n-1}).
    \]
    First, we can define the conjugation action by $A_{n-2}$ and~$R$ on $Q$ because $H_{n-1}$ is invariant under conjugation by both $A_{n-2}$ and $R$.
    Let $\pi_Q$ be the projection of $\prod_3 S_n$ on~$Q$.
    We consider the following chain of subgroups in $Q$:
    \begin{align*}
        1 
        &< M_2 = \pi_Q(D_3(S_{n-1})) \\
        &< M_1 = \pi_Q(D_3(S_{n-1})\pres{\zeta(s)}{s \in S_{n-1}})\\
        &< M_0 = \pi_Q(\prod_3 S_{n-1}).
    \end{align*}
    Again, note that $|M_0:M_k|=3^k$.
    
    By the same token as the base case, these groups are $R$-invariant.
    Since $\psi(S_{n-1}) \subgp \prod_3 S_{n-2}$, one can deduce by strong induction that $\psi(A_{n-1}) \subgp (\prod_3 A_{n-2})A_0$, which implies that the action of $A_{n-1}$ on $Q$ by conjugation is well defined, as $Q$ is $A_0$-invariant.
    As conjugation of $A_{n-2}$ on the quotient $S_{n-1}/H_{n-1}$ is trivial, we have that $[M_k, A_{n-1}] = [M_k, A_0]$.
    Moreover, each $M_k$ is normalised by $A_{n-1}$ whenever it is normalised by $A_0 = S_0$.
    Since $S_0$ acts only on the first level, i.e. only permuting the entries of the tuples, the choice of tuples generating the $M_k$ yields $A_0$-invariant groups, as they have the same tuple structure as in the base case.
    Hence, the groups $M_k$ are $A_{n-1}$-invariant.

    Now, let us set $M := M_{\mu_n}$.
    By Lemma \ref{lem:a-by-cpgp} with $W = Q \semidi A_0 = Q\gen{\psi(\sigma)}$ and $N = M$, we have $|M:[M,A_{n-1}]|=|M:[M,A_0]| = |C_M(\psi(\sigma))| = 3$.
    We then set $S_n$ and $H_n$ to be the lifts of $M$ and $[M,A_{n-1}]$ to $\psi^{-1}(\prod_3 S_{n-1})$, respectively.
    The choice of $S_n$ and $H_n$ satisfies the conditions (i), (ii), and (iii).

    The self-similarity of the group $\itsemidi{S}$ follows from Theorem \ref{thm:selfsimlvltransGS}.
    While the level-transitivity of the group $\itsemidi{S}$ follows from the transitivity of the local action of the group $S_n$ on the set $\{1,2,3\}$ by the same theorem, since $\psi^{-1}(D_{3^n}(\sigma)) \subgp \dotsb \subgp \psi^{-1}(D_3(S_{n-1})) \subgp S_n$.
    Lastly, the statement on Hausdorff dimension follows from the fact that 
    \[
        \log_3|\prod_3S_{n-1}:\psi(S_n)| 
        = \log_3 3^{\mu_n} 
        = \mu_n,
    \]
    and the remark at the beginning of the section.
\end{proof}

\begin{remark}
    The chains of subgroups in Lemma \ref{lem:fractalchain} correspond to the equations
    \begin{align*}
        x_1 = \dotsb = x_d\\
        x_1 + \dotsb + x_d = 0
    \end{align*}
    where $d = 3$ and $x_1, \dotsc, x_d \in \ZZ/d\ZZ \iso C_d$.
    In general, these are all the $\Sym{d}$-invariant equations, which is the reason why the chain is $A_{n-1}$- and $R$-invariant.
    If $d > 3$, then one needs to find more equations which are not particularly obvious.
    For this reason, we restrict ourselves to $d = 3$.
\end{remark}

Upon replacing each $S_n$ by a copies of an appropriately chosen $S_k$, as a subgroup of $\Rist_{\Aut(T)}(n)$, in the same manner as \cite{GSgroups}*{Proposition 5.7(ii)}, we obtain a new sequence $\tld{\mc{S}}$ which yields a self-similar branch group $\itsemidi{\tld{S}}$ with the same Hausdorff dimension as $\itsemidi{S}$; see \cite{GSgroups}*{Theorem A(iv)}.
Moreover, as products of $S_k$ is $\Sym{3}$-invariant, if each $S_n$ is $R$-invariant, then each $\tld{S}_n$ is $R$-invariant as well.
We summarise this discussion in the following lemma:

\begin{lemma}
\label{lem:Hgroup}
    For $\alpha \in [0,1]$, there exists a self-similar, branch, $R$-invariant $\itsemidi{S}$ group $H$ in $W_3$ with Hausdorff dimension $\alpha$ in $W_3$.
\end{lemma}

Then we obtain the following:
    
\begin{lemma}
\label{lem:overgroup}
    Let $H:= \itsemidi{S} \leq W_3$ be an $R$-invariant self-similar branch group of Hausdorff dimension $\alpha \in [0, \log{3}/\log{3!}]$ in $\Aut(T)$.
     Define 
    \[
        G := \gen{H , R} \leq \Aut(T).
    \]
    Then $G$ is self-similar and contains $H$ as a finite-index normal subgroup.
    Furthermore, $G_H = G$. 
\end{lemma}

\begin{proof}
    As $H$ and $R$ are self-similar, the group $G$ is also self-similar.
    Furthermore, the group $H$ is normal in $G$ as $H$ is $R$-invariant.
    Indeed, as $H \inter R = 1$, we have
    \[
        G \iso H \semidi R.
    \]
    As $R$ is finite, it is plain that $H$ has finite index in $G$.
    Since $H$ is self-similar and $r|_v = r$ for any $r \in R$ and $v \in T$, we have that any $g = hr \in G$ satisfies
    \[
        (g|_v)(g|_w)^{-1} = (h|_v r) (r^{-1} h|_w^{-1}) = h|_v h|_w^{-1} \in H
    \]
    for any vertices $v, w \in T$.
    Therefore, $G = G_H$.
\end{proof}

\begin{proof}[Proof of Theorem \textnormal{\ref{thm:idphdimFPP}(ii)}]
    Fix an $\alpha \in [0 ,{\log(3)}/{\log(3 !)}]$.  
    Let $G = H \semidi R$ be the self-similar group defined in Lemma~\ref{lem:overgroup}, with $H$ a self-similar branch $\itsemidi{S}$ group of Hausdorff dimension $\alpha$ given by Lemma \ref{lem:Hgroup}.
    Since $H$ has finite index in $G$, the overgroup $G$ is also a branch group and has the same Hausdorff dimension as $H$. 
    
    We conclude this proof by showing that $G$ has bad monodromy over $H$. 
    First, as $G = G_H$, they have the same action on the first level. 
    Furthermore, the actions of $G$ and $H$ on the first level induce a short exact sequence \[
    1 \longrarw \pi_1 (H) \longrarw \pi_1 (G) \longrarw \pi_1(R) \longrarw 1 .
    \] 
    Observe that the coset $\pi_1(g_a)\pi_1(H) = a\pi_1(H)$ in $\pi_1(G)$ consists of permutations on $\mc{L}_1 = \{1, 2, 3\}$ of the form $(2 \; 3)(1 \; 2 \; 3)^k$ for some $k \in \{0,1,2\}$.
    Therefore, each element $(2 \; 3)(1 \; 2 \; 3)^k$ has the fixed point $1^{(1 \; 2 \; 3)^{-k}} \in \mc{L}_1$.
    By Theorem~\ref{thm:badmonodromyFPP}, we get:
    \[
    \FPP(G_H) \geq \frac{|R| - 1}{|R|} = \frac{1}{2} > 0 .
    \] 
    Hence, we may take $H_2 = G_H = G$, which is a finite extension of $H$.
    Obviously, we can take $H_1$ to be $H$ by Lemma \ref{lem:Hgroup}.
\end{proof}

\bibliography{references}

\end{document}